\documentclass[12pt]{article}
\usepackage{amsmath, amssymb, amsthm, tikz, subcaption, longtable, array, listings, mathtools, enumitem, lineno, setspace, adjustbox}
\usetikzlibrary{positioning,fit,calc,decorations.pathreplacing}
\usetikzlibrary{fit,backgrounds}
\usepackage[colorlinks = true]{hyperref}
\usepackage[margin = 2 cm]{geometry}
\usepackage{tocloft}

\newcolumntype{P}[1]{>{\centering\arraybackslash}p{#1}}

\title{Non-Isomorphic Groups with Isomorphic Prime Order Element Graphs}
\author{Tapa Manna$^a$\thanks{Email: \texttt{mannatapa24@gmail.com}} \\ 
\small{Department of Mathematics, National Institute of Technology Agartala, Jirania, Tripura, India - 799046}\\ }
\date{}

\newtheorem{lemma}{\bf Lemma}[section]

\newtheorem{theorem}{\bf Theorem}[section]

\newtheorem{corollary}{\bf Corollary}[section]
\newtheorem{definition}{\bf Definition}[section]

\begin{document}
\maketitle

\begin{abstract}
	The recognition of finite groups through their associated graphs is a fundamental problem in algebraic graph theory. We explore this problem through prime order element (POE) graphs, focusing on their realisations by non-isomorphic finite groups. For finite groups $N$ and $K$ of coprime orders with $|K|$ odd, we prove that $N\rtimes_\alpha K$ and $N\times K$ have isomorphic POE graphs if and only if every prime-order element of $K$ acts trivially on $N$. For distinct odd primes $p<q$, we completely classify POE-equivalence at orders $p^2q$ and $pq^2$ and establish an exact existence criterion at order $p^2q^2$. More generally, for distinct odd primes $p,q$, we characterise POE-equivalence among semidirect products
	$\mathbb{F}_p^n\rtimes_T\mathbb{Z}_q$ through the dimension of
	the fixed-point space and enumerate the group isomorphism types
	in each equivalence class. Furthermore, we establish the existence of non-isomorphic finite groups admitting bijections that preserve both individual element orders and all pairwise product orders.
\end{abstract}


\medskip


\tableofcontents

\section{Introduction}
Graphs associated with finite groups provide a natural
framework for investigating how algebraic information
is encoded in combinatorial structures
\cite{cameron2022graphs}. A central problem is to determine how much of the underlying group structure can be recovered from
such graphs. The existence of non-isomorphic groups with isomorphic
associated graphs raises a natural question about the
limitations of graph-based group recognition.
The prime order element graph, introduced in
\cite{manna2025prime}, offers a natural setting for
studying this phenomenon, as its adjacency relation
is governed by the orders of pairwise products of
group elements. We recall its definition below.

\begin{definition}
	Let $G$ be a finite group and let $o(x)$ denote
	the order of an element $x\in G$.
	The prime order element graph of $G$, denoted
	by $\Gamma(G)$, is the simple undirected graph
	with vertex set $V(\Gamma(G))=G$ and edge set
	\[
	E(\Gamma(G))=
	\bigl\{\{x,y\}:x,y\in G,\ x\neq y,\
	o(xy)\text{ is prime}\bigr\}.
	\]
\end{definition}
Since $xy$ and $yx$ are conjugate in $G$,
the adjacency relation is symmetric. Forbidden-subgraph characterizations of these graphs were investigated in \cite{manna2024forbidden}.

Two finite groups $G$ and $H$ are called
POE-equivalent if $\Gamma(G)\cong\Gamma(H)$.
Momen \cite[Theorem~2.4]{momen2026characterization}
established that groups of order $pq$, where $p$
and $q$ are primes, are determined up to isomorphism
by their POE graphs. We investigate the failure
of this recognition property beyond these orders.

While small-order group classifications and
isomorphism criteria for elementary abelian-by-cyclic
semidirect products are known
\cite{dietrich2022groups,easdown2016semidirect},
our focus is on determining and enumerating
distinct group isomorphism types realising
a common POE graph.

\medskip
\noindent\textbf{Main results.}
The principal contributions of this paper are as follows.

\begin{enumerate}
	
	\item \textbf{Structural criterion.}
	For finite groups $N$ and $K$ of coprime orders,
	with $|K|$ odd, \autoref{thm:pnq-first-family} characterizes
	POE-equivalence between $N\rtimes_\alpha K$
	and $N\times K$ in terms of the equality of their
	numbers of prime-order elements and the triviality
	of the action of every prime-order element of $K$.
	
	\item \textbf{Small-order classification.}
	For distinct odd primes $p<q$,
	\autoref{thm:main-classification}--\autoref{thm:pq2-equivalence-classes}
	establish exact existence criteria for
	non-isomorphic POE-equivalent groups of orders
	$p^2q$, $pq^2$ and $p^2q^2$, and completely
	determine the POE-equivalence classes at
	the first two orders.
	
	\item \textbf{Classification and exact realisation counts.}
	\autoref{thm:general-frobenius-multiplicity}--\autoref{thm:fixed-space-classification} establish that POE-equivalence
	among semidirect products
	$\mathbb F_p^n\rtimes_T\mathbb Z_q$, where $T^q=I$,
	is characterized precisely by the dimension of
	the fixed-point space of $T$.
	We determine all equivalence classes and their
	exact sizes, and establish the existence of
	bijections preserving individual element orders
	and the orders of all pairwise products within
	each class.
	
\end{enumerate}

\medskip
\noindent\textbf{Notation and basic facts.}
Throughout, all groups are finite. All graphs
are simple and undirected.
Let $\mathbb Z_m$ denote the cyclic group of order $m$,
and let $\mathbb Z_p^n$ denote the elementary abelian
group $(\mathbb F_p^n,+)$ for a prime $p$. For finite groups $N$ and $K$, we write $N\times K$ for their
direct product and $N\rtimes_\alpha K$ for their semidirect
product with respect to the action
$\alpha:K\to\operatorname{Aut}(N)$.
For a graph $X$, write $\Delta(X)$ for its maximum degree.
Let $K_n$ denote the complete graph on $n$ vertices
and $M_k$ a matching of size $k$.

For a finite group $G$, put
$S(G)=\{x\in G:o(x)\text{ is prime}\}$.
By \cite[Theorem~2.1]{manna2025prime},
\[
\deg_{\Gamma(G)}(x)=
\begin{cases}
	|S(G)|-1, & x^2\in S(G),\\
	|S(G)|,   & x^2\notin S(G).
\end{cases}
\]
In particular, the identity vertex attains the
maximum degree, so
\begin{equation}
	\label{eq:poe-max-degree}
	\Delta(\Gamma(G))=|S(G)|.
\end{equation}
Consequently, POE-equivalent groups have the
same number of prime-order elements.

\medskip
\noindent\textbf{Organisation of the paper.}
\autoref{section_2} establishes a structural criterion for POE-equivalence and develops constructions of non-isomorphic groups with isomorphic POE graphs. \autoref{section_3} provides existence criteria and classifications at small group orders. \autoref{section_4} extends the investigation to elementary abelian-by-cyclic groups, obtaining a general classification, exact realisation counts and order-preserving bijections. \autoref{section_5} concludes with the implications of these results for group recognition.

\section{General POE-Equivalence and Constructions}\label{section_2}

We begin with a structural criterion for determining
when a coprime semidirect product and its corresponding
direct product have isomorphic prime order element
graphs.

\begin{theorem}\label{thm:pnq-first-family}
	Let $N$ and $K$ be finite groups such that $|K|$
	is odd and $\gcd(|N|,|K|)=1$. Let
	$\alpha:K\longrightarrow\operatorname{Aut}(N)$
	be a homomorphism, and put
	$G=N\rtimes_\alpha K$, $H=N\times K.$
	Let $P(K)$ be the subgroup of $K$ generated by
	all its prime-order elements. Then the following
	conditions are equivalent:
	\begin{enumerate}
		\item $\Gamma(G)\cong\Gamma(H)$;
		\item $|S(G)|=|S(H)|$;
		\item $P(K)\leq\ker\alpha$.
	\end{enumerate}
	Moreover, if $\alpha$ is nontrivial, then
	$G\not\cong H$.
\end{theorem}

\begin{proof}
	$(1)\Rightarrow(2)$ follows immediately from \autoref{eq:poe-max-degree}.
	
	$(2)\Rightarrow(3)$.
	For each $k\in S(K)$, put $C_N(k)=\{a\in N:\alpha(k)(a)=a\}.$
	Since $\gcd(|N|,|K|)=1$, every prime-order
	element of $G$ projecting onto $k$ is conjugate
	to $(e,k)$ by an element of $N$.
	Indeed, this follows from Sylow conjugacy
	in $N\rtimes_\alpha\langle k\rangle$.
	The number of such conjugates is
	$[N:C_N(k)]$. Consequently,
	\[
	|S(G)|=|S(N)|+
	\sum_{k\in S(K)}[N:C_N(k)].
	\]
	On the other hand, $|S(H)|=|S(N)|+|S(K)|.$
	Thus condition (2) yields
	\[
	\sum_{k\in S(K)}
	\bigl([N:C_N(k)]-1\bigr)=0.
	\]
	Since every summand is nonnegative,
	$C_N(k)=N$ for every $k\in S(K)$.
	Hence $\alpha(k)=\mathrm{id}_N$ for every
	$k\in S(K)$, and therefore
	$P(K)\leq\ker\alpha$.
	
	$(3)\Rightarrow(1)$.
	Since $|K|$ is odd, put $h=(|K|+1)/2$ and
	define the bijection
	\[
	\Phi:G\longrightarrow H,\qquad
	\Phi(a,k)=(\alpha(k)^{-h}(a),k).
	\]
	For distinct elements $x=(a,k)$ and $y=(b,l)$,
	write $A=\alpha(k)$ and $c=aA(b)$.
	Then $xy=(c,kl)$.
	
	If $o(kl)$ is composite, neither $xy$ nor
	$\Phi(x)\Phi(y)$ has prime order.
	Otherwise, $kl=e$ or $kl\in S(K)$, so
	$\alpha(kl)=\mathrm{id}_N$ by condition (3).
	Consequently, $\alpha(l)=A^{-1}$.
	Since $A^{|K|}=\mathrm{id}_N$ and
	$2h=|K|+1$, we have $A^h=A^{1-h}$.
	It follows that
	\[
	\begin{aligned}
		\Phi(x)\Phi(y)
		=(A^{-h}(a)A^h(b),kl)
		=(A^{-h}(c),kl).
	\end{aligned}
	\]
	As $\alpha(kl)=\mathrm{id}_N$ and
	automorphisms preserve element orders,
	\[
	o_G(xy)
	=\operatorname{lcm}(o_N(c),o(kl))
	=o_H(\Phi(x)\Phi(y)).
	\]
	Thus $\Phi$ preserves adjacency in both
	directions, proving $\Gamma(G)\cong\Gamma(H)$.
	
	Finally, suppose that $G\cong H$.
	Since $H$ has a normal Hall subgroup \cite{isaacs2008finite} of order $|K|$, so does $G$.
	Such a normal Hall subgroup is the unique
	subgroup of its order. Consequently, the
	canonical copy of $K$ is normal in $G$.
	As $N$ and $K$ are normal subgroups with
	trivial intersection, they centralize each
	other. Hence $\alpha$ is trivial.
\end{proof}

\begin{corollary}\label{cor:cyclic-complement}
	Let $m>1$ be an odd integer and let $N$ be a
	finite group with $\gcd(|N|,m)=1$.
	Suppose that $\alpha\in\operatorname{Aut}(N)$
	satisfies $\alpha^m=\mathrm{id}_N$, where
	$i\in\mathbb Z_m$ acts on $N$ as $\alpha^i$. Then
	\[
	\Gamma(N\rtimes_\alpha\mathbb Z_m)
	\cong\Gamma(N\times\mathbb Z_m)
	\quad\Longleftrightarrow\quad
	\alpha^{m/\operatorname{rad}(m)}=\mathrm{id}_N,
	\]
	where
	\[
	\operatorname{rad}(m)=
	\prod_{\substack{r\mid m\\ r\text{ prime}}}r
	\]
	denotes the product of the distinct prime divisors
	of $m$.
	
	In particular, if $p$ and $q$ are distinct odd primes
	with $p\mid(q-1)$ and $n\geq2$, then
	\[
	(\mathbb F_q,+)\rtimes_\lambda\mathbb Z_{p^n}
	\quad\text{and}\quad
	(\mathbb F_q,+)\times\mathbb Z_{p^n}
	\]
	are non-isomorphic POE-equivalent groups, where
	$\lambda\in\mathbb F_q^\times$ has multiplicative
	order $p$, and the action of $i\in\mathbb Z_{p^n}$
	on $u\in\mathbb F_q$ is given by
	$u\mapsto\lambda^i u$.
\end{corollary}

\begin{proof}
	For $K=\langle z\rangle\cong\mathbb Z_m$, we have
	$P(K)=\langle z^{m/\operatorname{rad}(m)}\rangle.$
	Hence the equivalence follows from \autoref{thm:pnq-first-family}.
	For $m=p^n$, we have
	$m/\operatorname{rad}(m)=p^{n-1}$.
	Taking the action induced by multiplication
	by $\lambda$ gives the asserted examples.
\end{proof}
We now turn to a different mechanism for
constructing non-isomorphic groups with
the same prime order element graph.
Finite groups in which
every nonidentity element has prime order have
been studied in \cite{deaconescu1989prime, cheng1993corrigendum}. For groups of odd order, this property
determines the prime order element graph
up to isomorphism. We show it in the next Lemma.

\begin{lemma}\label{lem:prime-order-matching}	
	Let $X$ be a finite group of odd order $n$
	in which every nonidentity element has
	prime order. Then $\Gamma(X)$ is obtained
	from $K_n$ by deleting a matching of size
	$(n-1)/2$, consisting of the inverse pairs
	$\{x,x^{-1}\}$ for $x\in X\setminus\{e\}$.		
\end{lemma}

\begin{proof}
	Let $x,y\in X$ be distinct. Since every nonidentity element of $X$ has prime order, $x\sim y \Longleftrightarrow xy\neq e.$ On the other hand,
	$xy=e \Longleftrightarrow y=x^{-1}.$ Thus the only nonadjacent pairs of distinct vertices are the inverse
	pairs $\{x,x^{-1}\}$.
	
	Since $|X|$ is odd, $X$ contains no nonidentity involution. Hence $x\neq x^{-1}$ for every $x\neq e$, and the nonidentity elements split into $(n-1)/2$ disjoint inverse pairs. Therefore $\Gamma(X)$ is obtained
	from $K_n$ by deleting a matching of size $(n-1)/2$.
\end{proof}
\section{Classification of POE-Equivalent Groups of Small Orders}\label{section_3}

We now investigate POE-equivalence among groups
of orders $p^2q$, $pq^2$, and $p^2q^2$, where
$p<q$ are distinct odd primes. For a positive
integer $n$, let $\mathcal{E}(n)$ denote the
assertion that there exist non-isomorphic
groups $G$ and $H$ of order $n$ such that
$\Gamma(G)\cong\Gamma(H)$.
We first establish the existence criteria for
such pairs and then determine the complete
POE-equivalence classes at orders $p^2q$
and $pq^2$.

Throughout this section, let $p<q$ be distinct
odd primes. For any group $G$ of order $p^a q^b$,
where $1\leq a,b\leq2$, the number of Sylow
$q$-subgroups belongs to $\{1,p,p^2\}$ and is
congruent to $1$ modulo $q$. Since $q>p+1$,
the possibilities $p$ and $p^2$ are excluded.
Thus the Sylow $q$-subgroup $Q$ is normal, and
$G=Q\rtimes P$ for a Sylow $p$-subgroup $P$.

\begin{lemma}\label{lem:p2q-necessity}
	Let $p<q$ be distinct odd primes such that
	$p\nmid(q-1)$. Then no two non-isomorphic
	groups of order $p^2q$ have isomorphic
	Prime Order Element Graphs.
\end{lemma}

\begin{proof}
	Write $G=Q\rtimes P$, where $Q\cong\mathbb Z_q$.
	Since $p\nmid(q-1)=|\operatorname{Aut}(Q)|$,
	the action of $P$ on $Q$ induced by conjugation is trivial. Thus the only isomorphism types are $\mathbb Z_q\times\mathbb Z_{p^2}$ and $\mathbb Z_q\times\mathbb Z_p^2$.
	By \autoref{eq:poe-max-degree}, their POE graphs have maximum degrees $p+q-2$ and $p^2+q-2$, respectively.
	Hence they are not POE-equivalent.
\end{proof}

\begin{lemma}\label{lem:pq2-necessity}
	Let $p<q$ be distinct odd primes such that
	$p\nmid(q-1)$. Then no two non-isomorphic
	groups of order $pq^2$ have isomorphic
	Prime Order Element Graphs.
\end{lemma}

\begin{proof}
	By Sylow's theorems, every group of order $pq^2$
	has the form $G=Q\rtimes\mathbb Z_p$, where
	$Q\cong\mathbb Z_{q^2}$ or $\mathbb Z_q^2$.
	Since $p\nmid(q-1)$, the cyclic kernel admits
	only the trivial action.
	
	For $Q\cong\mathbb Z_q^2$, any nontrivial action
	of $\mathbb Z_p$ is irreducible.
	Indeed, since $p\nmid(q-1)$, a reducible action
	would have both eigenvalues equal to $1$ and,
	by semisimplicity, would be trivial.
	Such an action exists precisely when
	$p\mid(q+1)$ and is represented by multiplication
	by an element of order $p$ in
	$\mathbb F_{q^2}^{\times}$.
	Since this multiplicative group has a unique
	subgroup of order $p$, all nontrivial actions
	yield a single group isomorphism type.
	
	Thus the possible groups are
	$G_1=\mathbb Z_{q^2}\times\mathbb Z_p$,
	$G_2=\mathbb Z_q^2\times\mathbb Z_p,$
	and, when $p\mid(q+1)$, the irreducible
	semidirect product $G_3$.
	Every nonidentity element of $G_3$ has prime
	order, because the action is fixed-point-free.
	Consequently, by \autoref{eq:poe-max-degree},
	\[
	\begin{aligned}
		\Delta(\Gamma(G_1))&=p+q-2,\\
		\Delta(\Gamma(G_2))&=p+q^2-2,\\
		\Delta(\Gamma(G_3))&=pq^2-1.
	\end{aligned}
	\]
	These values are pairwise distinct, proving
	the assertion.
\end{proof}

The preceding lemmas establish the
obstructions to POE-equivalence at orders
$p^2q$ and $pq^2$ when $p\nmid(q-1)$.
Together with the constructions in
\autoref{section_2}, they lead to the following
existence criteria.

\begin{theorem}\label{thm:main-classification}
	Let $p<q$ be distinct odd primes. Then
	\[
	\begin{aligned}
		\mathcal E(p^2q)&\iff p\mid(q-1),\quad
		\mathcal E(pq^2)&\iff p\mid(q-1),\quad
		\mathcal E(p^2q^2)&\iff p\mid(q^2-1).
	\end{aligned}
	\]
\end{theorem}

\begin{proof}
	The necessity of the first two equivalences follows
	from \autoref{lem:p2q-necessity}--\autoref{lem:pq2-necessity}. If $p\mid(q-1)$, \autoref{thm:pnq-first-family}
	gives $\mathcal{E}(p^2q)$. To establish $\mathcal{E}(pq^2)$, choose $\lambda\in\mathbb{F}_q^\times$
	of order $p$ and consider the groups
	\[
	G_1=\mathbb{F}_q^2\rtimes_{T_1}\mathbb{Z}_p,
	\qquad
	G_2=\mathbb{F}_q^2\rtimes_{T_2}\mathbb{Z}_p,
	\]
	where $T_1=\operatorname{diag}(\lambda,\lambda)$ and
	$T_2=\operatorname{diag}(\lambda,\lambda^{-1})$.
	These groups are non-isomorphic, since $T_1$ is scalar
	whereas no nonidentity power of $T_2$ is scalar.
	Both actions are fixed-point-free, so every nonidentity
	element of either group has prime order.
	Consequently, both POE graphs are obtained from $K_{pq^2}$
	by deleting a matching of size $(pq^2-1)/2$.
	Hence $\mathcal{E}(pq^2)$ holds.
	
	Suppose that $p\mid(q^2-1)$. Choose
	$\lambda\in\mathbb F_{q^2}^{\times}$ of order $p$
	and define $\alpha(a)=\lambda a$ on
	$N=(\mathbb F_{q^2},+)$. By \autoref{thm:pnq-first-family},
	$N\rtimes_\alpha\mathbb Z_{p^2}$ and
	$N\times\mathbb Z_{p^2}$ are non-isomorphic
	but POE-equivalent. Hence $\mathcal{E}(p^2q^2)$ holds.
	
	Conversely, suppose that $p\nmid(q^2-1)$.
	Write $G=Q\rtimes P$. Since
	\[
	|\operatorname{Aut}(\mathbb Z_{q^2})|=q(q-1),
	\qquad
	|\operatorname{Aut}(\mathbb Z_q^2)|
	=(q^2-1)(q^2-q),
	\]
	neither automorphism group has order divisible
	by $p$. Hence the action is trivial and
	$G\cong P\times Q$.
	
	The four possible group isomorphism types
	have maximum degrees
	\[
	p+q-2,\quad p^2+q-2,\quad
	p+q^2-2,\quad p^2+q^2-2,
	\]
	respectively. These are pairwise distinct
	since $p<q$. Hence their POE graphs are
	pairwise non-isomorphic.
\end{proof}

\begin{theorem}\label{thm:p2q-equivalence-classes}
	Let $p<q$ be distinct odd primes with
	$p\mid(q-1)$, and let
	$\alpha\in\operatorname{Aut}(\mathbb{Z}_q)$ have order $p$.
	Put $A=\mathbb{Z}_q\times \mathbb{Z}_{p^2}$,
	$B=\mathbb{Z}_q\rtimes_\alpha \mathbb{Z}_{p^2},$
	where a generator of $\mathbb{Z}_{p^2}$ acts as $\alpha$.
	Among groups of order $p^2q$, the isomorphism
	types of $A$ and $B$ form the unique
	POE-equivalence class containing more than
	one group isomorphism type.
	Every other group of this order is determined
	up to isomorphism by its prime order element
	graph.
\end{theorem}

\begin{proof}
	By \autoref{thm:pnq-first-family}, $A\not\cong B$ but
	$\Gamma(A)\cong\Gamma(B)$.
	
	If $P\cong\mathbb Z_{p^2}$, the action image
	has order $1$, $p$ or $p^2$, yielding $A$, $B$
	or $D=\mathbb Z_q\rtimes_\beta\mathbb Z_{p^2}$,
	respectively, where $\beta$ has order $p^2$.
	Each image determines a unique isomorphism type,
	since $\operatorname{Aut}(\mathbb Z_q)$ is cyclic.
	
	If $P\cong\mathbb Z_p^2$, the action image
	has order $1$ or $p$, giving
	$\mathbb Z_q\times\mathbb Z_p^2$ or
	$\mathbb Z_p\times(\mathbb Z_q\rtimes_\alpha
	\mathbb Z_p)$, respectively.
	The latter decomposition follows by choosing
	a basis of $P$ adapted to the kernel of the action.
	
	Using \autoref{eq:poe-max-degree} and the prime-order counting
	argument in \autoref{thm:pnq-first-family}, we obtain the relation between $X$ and $\Delta(\Gamma(X))$ as follows:
	\[
	\begin{array}{lc}
		X & \Delta(\Gamma(X))\\ \hline
		A,B & p+q-2\\
		\mathbb Z_q\times\mathbb Z_p^2
		& p^2+q-2\\
		D   & pq-1\\
		\mathbb Z_p\times(\mathbb Z_q\rtimes_\alpha
		\mathbb Z_p)
		& (p^2-p)q+p+q-2
	\end{array}
	\]
	Here $D$ exists precisely when $p^2\mid(q-1)$.
	For the last row, the number of elements of
	order $p$ is $p(1+q(p-1))-1$, while the
	number of elements of order $q$ is $q-1$.
	
	Since $q>p+1$, the displayed degrees are
	strictly increasing. Thus $\{[A],[B]\}$
	is the unique non-singleton POE-equivalence
	class, where $[X]$ denotes the group
	isomorphism type of $X$.
\end{proof}

\begin{theorem}\label{thm:pq2-equivalence-classes}
	Let $p<q$ be distinct odd primes with
	$p\mid(q-1)$, and choose
	$\lambda\in\mathbb F_q^\times$ of order $p$.
	For $r\in\mathbb F_p^\times$, put
	\[
	T_r=\operatorname{diag}(\lambda,\lambda^r),
	\qquad
	F_r=\mathbb F_q^2\rtimes_{T_r}\mathbb{Z}_p.
	\]
	Then
	\[
	F_r\cong F_s
	\quad\Longleftrightarrow\quad
	s=r\text{ or }s=r^{-1}.
	\]
	The groups $F_r$ represent exactly $(p+1)/2$
	group isomorphism types, all having prime
	order element graph $K_{pq^2}\setminus M,$ where $M$ is a matching of size $(pq^2-1)/2$.
	
	Among groups of order $pq^2$, these types form
	the unique POE-equivalence class containing
	more than one group isomorphism type.
	Every group outside this class is determined
	up to isomorphism by its prime order element
	graph.
\end{theorem}

\begin{proof}
	Since $\lambda$ has order $p$ and $r\in\mathbb F_p^\times$,
	every nonidentity power of $T_r$ is fixed-point-free.
	Thus every element outside $\mathbb F_q^2$ has order $p$,
	while every nonidentity element of $\mathbb F_q^2$
	has order $q$. Hence, by
	\autoref{lem:prime-order-matching}, $\Gamma(F_r)\cong K_{pq^2}\setminus M_{(pq^2-1)/2}.$ Since $\mathbb F_q^2$ is the unique Sylow $q$-subgroup
	of each group, any isomorphism $F_r\to F_s$ induces
	a linear isomorphism on this subgroup and an
	automorphism of the quotient $\mathbb Z_p$.
	Consequently, $F_r\cong F_s$ if and only if $T_r$
	is similar to $T_s^k$ for some $k\in\mathbb F_p^\times$.
	Comparing eigenvalues gives $\{1,r\}=\{k,ks\},$
	which is equivalent to $s=r$ or $s=r^{-1}$.
	The involution $r\mapsto r^{-1}$ has exactly two
	fixed points, so there are $(p+1)/2$ isomorphism types.
	
	Every group of order $pq^2$ is of the form
	$Q\rtimes\mathbb Z_p$, where $Q$ is its normal
	Sylow $q$-subgroup.
	For $Q\cong\mathbb Z_{q^2}$, the cyclic
	automorphism group gives exactly two types,
	corresponding to the trivial and nontrivial
	actions. The latter is fixed-point-free,
	since the kernel of reduction modulo $q$
	has order $q$.
	
	For $Q\cong\mathbb Z_q^2$, the action is
	diagonalizable over $\mathbb F_q$.
	According as the multiplicity of the eigenvalue
	$1$ is $2$, $1$ or $0$, we obtain
	$\mathbb Z_q^2\times\mathbb Z_p$,
	$\mathbb Z_q\times(\mathbb Z_q\rtimes\mathbb Z_p)$,
	or $F_r$, respectively.
	
	By \autoref{eq:poe-max-degree} and the counting argument in
	\autoref{thm:pnq-first-family}, we obtain the relation between $X$ and $\Delta(\Gamma(X))$ as follows:
	\[
	\begin{array}{lc}
		X & \Delta(\Gamma(X))\\ \hline
		\mathbb Z_{q^2}\times\mathbb Z_p
		& p+q-2\\
		\mathbb Z_q^2\times\mathbb Z_p
		& p+q^2-2\\
		\mathbb Z_q\times(\mathbb Z_q\rtimes\mathbb Z_p)
		& q^2-1+(p-1)q\\
		\mathbb Z_{q^2}\rtimes\mathbb Z_p
		& q-1+(p-1)q^2\\
		F_r & pq^2-1
	\end{array}
	\]
	where the displayed semidirect products
	involve nontrivial actions.
	These degrees are strictly increasing for
	$2<p<q$. Hence only the last row yields a
	non-singleton POE-equivalence class, of
	size $(p+1)/2$.
\end{proof}

\section{Exact Realisation Counts}\label{section_4}

The preceding section identifies the non-singleton
POE-equivalence classes at small mixed-prime orders.
We now develop a general classification for elementary
abelian-by-cyclic groups.
While the enumeration of such semidirect products
has an established algebraic foundation
\cite{eick2018enumeration,mayr1999fixed},
our focus is on determining which group isomorphism
types realise the same prime order element graph
and how much algebraic information their common
graph retains.

\begin{theorem}\label{thm:general-frobenius-multiplicity}
	Let $p$ and $q$ be distinct odd primes. Put
	$f=\operatorname{ord}_q(p)$ and $s=(q-1)/f$.
	Let $m\geq1$ and $n=fm$.
	
	Consider all groups
	\[
	G=V\rtimes_T\mathbb Z_q,\qquad V=\mathbb F_p^n,
	\]
	where $T^q=I$ and $\ker(T^j-I)=\{0\}$ for
	$1\leq j<q$. Then the number of group
	isomorphism types in this class is
	\[
	N_{p,q}(n)=
	\frac{1}{s}
	\sum_{d\mid\gcd(s,m)}
	\varphi(d)
	\binom{m/d+s/d-1}{s/d-1},
	\]
	where $\phi$ denotes Euler's totient function
	(see \cite[Section~5.5]{hardy2008introduction}).
	Moreover, all these groups have isomorphic
	prime order element graphs, namely
	$\Gamma(G)\cong
	K_{p^nq}\setminus M_{(p^nq-1)/2}.$
	
	Furthermore, for any two groups $G$ and $H$
	in this class, there exists a bijection
	$\psi:G\to H$ satisfying $o(\psi(x))=o(x)$, $o(\psi(x)\psi(y))=o(xy)$ for all $x,y\in G$.
	
	In particular, if $s,m\geq2$, then
	$N_{p,q}(n)\geq2$, and
	\[
	N_{p,q}(2f)=1+\left\lfloor\frac{s}{2}\right\rfloor.
	\]
\end{theorem}

\begin{proof}
	By Maschke's theorem \cite[Theorem~4.1.1]{etingof2011representation}, every fixed-point-free $\mathbb F_p\mathbb Z_q$-module has the form
	\[
	V\cong\bigoplus_{i=1}^{s}U_i^{m_i},
	\qquad m_i\geq0,\quad \sum_{i=1}^{s}m_i=m,
	\]
	where the $U_i$ are the $s$ nontrivial irreducible
	modules, each of dimension $f$.
	
	Two such semidirect products defined by $T$ and $T'$
	are isomorphic if and only if $T$ is similar to
	$(T')^a$ for some $a\in(\mathbb Z/q\mathbb Z)^\times$.
	Indeed, an isomorphism restricts to a linear
	isomorphism between the unique Sylow $p$-subgroups
	and induces an automorphism of the cyclic quotient.
	Conversely, such a similarity induces a group
	isomorphism.
	
	The enumeration of cyclic fixed-point-free
	automorphism groups was studied in
	\cite[Proposition 5.12]{mayr1999fixed}.
	By \cite[Theorem 3.3]{easdown2016semidirect},
	the isomorphism types correspond to orbits of
	the multiplicity tuples under the regular cyclic
	action of $(\mathbb Z/q\mathbb Z)^\times/\langle p\rangle$.
	An element of order $d$ has $s/d$ cycles of length $d$
	and fixes precisely
	$\binom{m/d+s/d-1}{s/d-1}$ tuples if $d\mid m$,
	and none otherwise. Burnside's lemma gives the
	asserted formula.
	
	Since $T^j-I$ is invertible and $T^{qj}=I$,
	we have $I+T^j+\cdots+T^{(q-1)j}=0$ for $1\leq j<q$.
	Hence every element outside $V$ has order $q$,
	while every nonidentity element of $V$ has order $p$.
	\autoref{lem:prime-order-matching} gives the
	asserted graph structure.
	
	Write $G=V\rtimes\langle z\rangle$ and
	$H=W\rtimes\langle w\rangle$.
	Choose a linear isomorphism $V\to W$ and arbitrary
	bijections $Vz^i\to Ww^i$ for $1\leq i\leq(q-1)/2$,
	extending them to the opposite cosets by
	$\psi(x^{-1})=\psi(x)^{-1}$.
	For $x\in Vz^i$ and $y\in Vz^j$, the order of $xy$
	is $q$ if $i+j\not\equiv0\pmod q$, and otherwise
	is $1$ or $p$ according as $y=x^{-1}$ or not.
	Thus $\psi$ preserves individual element orders
	and all pairwise product orders.
	
	Finally, for $s,m\geq2$, the tuples $(m,0,\ldots,0)$
	and $(m-1,1,0,\ldots,0)$ belong to distinct orbits.
	For $m=2$, the orbits are determined by the cyclic
	distance between the two entries, allowing repetition.
	Hence $N_{p,q}(2f)=1+\lfloor s/2\rfloor$.
\end{proof}

\begin{theorem}\label{thm:fixed-space-classification}
	Let $p,q$ be distinct odd primes and let $n\geq 1$.
	For $T,U\in\operatorname{GL}(n,p)$ satisfying
	$T^q=U^q=I$, put
	\[
	G_T=\mathbb F_p^n\rtimes_T\mathbb Z_q,
	\qquad
	G_U=\mathbb F_p^n\rtimes_U\mathbb Z_q.
	\]
	Then
	\[
	\Gamma(G_T)\cong\Gamma(G_U)
	\quad\Longleftrightarrow\quad
	\dim\ker(T-I)=\dim\ker(U-I).
	\]
	Consequently, the number of distinct POE-equivalence
	classes within this family is
	\[
	1+\left\lfloor\frac{n}{\operatorname{ord}_q(p)}
	\right\rfloor.
	\]
	Moreover, the class corresponding to a fixed-space
	dimension $r<n$ contains exactly $N_{p,q}(n-r)$
	group isomorphism types, while the class corresponding
	to $r=n$ contains only the direct product.
\end{theorem}

\begin{proof}
	Put $V=\mathbb F_p^n$ and $r=\dim\ker(T-I)$.
	By the counting formula in \autoref{thm:pnq-first-family},
	\[
	\Delta(\Gamma(G_T))=p^n-1+(q-1)p^{n-r},
	\]
	so POE-equivalence determines $r$.
	
	Conversely, Maschke's theorem yields
	$V=\ker(T-I)\oplus\operatorname{im}(T-I)$.
	Hence
	\[
	G_T\cong\mathbb Z_p^r\times
	\bigl(\mathbb F_p^{n-r}\rtimes_{T_0}\mathbb Z_q\bigr),
	\]
	where $T_0$ is the restriction of $T$ to
	$\operatorname{im}(T-I)$.
	If $r=n$, the action is trivial.
	Otherwise, $T_0$ is fixed-point-free.
	For equal values of $r$, the product-order preserving
	bijection of \autoref{thm:general-frobenius-multiplicity} extends by the identity on
	$\mathbb Z_p^r$ to an isomorphism of the corresponding POE graphs, since element orders in direct products are given
	by least common multiples.
	
	As every nontrivial irreducible
	$\mathbb F_p\mathbb Z_q$-module has dimension
	$f=\operatorname{ord}_q(p)$, the possible values
	of $r$ are precisely $n-fj$, where
	$0\leq j\leq\lfloor n/f\rfloor$.
	This gives the asserted number of classes.
	For each admissible $r<n$, the isomorphism criterion
	in the proof of \autoref{thm:general-frobenius-multiplicity} reduces the enumeration
	to the nontrivial module types, giving exactly
	$N_{p,q}(n-r)$ group isomorphism types.
\end{proof}

In particular, if $q\mid(p-1)$, then $f=1$,
$s=q-1$ and $m=n$ in the above formula,
giving the exact realisation count for
fixed-point-free split actions.

\section{Conclusion}\label{section_5}

The results obtained in this paper offer a unified perspective
on the relationship between finite group structures and the
realisations of their prime order element graphs. The structural criterion for coprime semidirect products identifies conditions under which distinct group structures give rise to the same graph.
The classifications at small group orders, together with the
exact realisation counts for elementary abelian-by-cyclic groups,
provide a systematic understanding of POE-equivalence.
Moreover, the existence of bijections preserving both individual
element orders and all pairwise product orders extends the
significance of these results beyond graph isomorphism.
These findings provide a framework for further investigations
into the recognition and classification of finite groups through
their associated graphs and element-order invariants.

\end{document}